\documentclass[11pt,a4paper]{article}
\usepackage[a4paper,left=26mm,right=26mm,top=26mm,bottom=26mm,headheight=15pt,headsep=14pt]{geometry}
\usepackage[T1]{fontenc}
\usepackage{lmodern,amsmath,amssymb,amsthm,booktabs,microtype,enumitem,fancyhdr,needspace}
\usepackage{xcolor}
\definecolor{ink}{RGB}{12,61,86}
\usepackage[colorlinks,linkcolor=ink,citecolor=ink,urlcolor=ink,bookmarksnumbered=true,pdfencoding=auto]{hyperref}
\hypersetup{pdftitle={Local concavity and sharp approximation of power-duration curves for flexible loads},
pdfauthor={Yuntao Bu},
pdfsubject={Scheduling, one-sided approximation and nonpreemptive loads},
pdfkeywords={demand response, scheduling, concavity, piecewise affine approximation, minimax error}}
\newcommand{\authorline}{%
  \medskip
  {\large Yuntao Bu\par}
  \smallskip
  {\small
  Tianjin Key Laboratory of Information Sensing and Intelligent Control,\\
  School of Automation and Electrical Engineering,\\
  Tianjin University of Technology and Education, Tianjin, China\\
  \href{mailto:ytbu@tute.edu.cn}{\texttt{ytbu@tute.edu.cn}}, \href{mailto:ytbu@tju.edu.cn}{\texttt{ytbu@tju.edu.cn}}\par}%
}
\setlist[enumerate]{label=\textup{(\roman*)},leftmargin=2.1em,itemsep=2pt,topsep=4pt,parsep=0pt}
\numberwithin{equation}{section}
\newtheorem{theorem}{Theorem}[section]
\newtheorem{proposition}[theorem]{Proposition}
\newtheorem{lemma}[theorem]{Lemma}
\newtheorem{corollary}[theorem]{Corollary}
\theoremstyle{definition}
\newtheorem{example}[theorem]{Example}
\newtheorem{remark}[theorem]{Remark}

\newcommand{\F}{\mathrm f}
\newcommand{\PR}{\mathrm p}
\newcommand{\NP}{\mathrm{np}}
\newcommand{\pmax}{P^*}

\newcommand{\eps}{\varepsilon}
\newcommand{\floor}[1]{\left\lfloor #1\right\rfloor}
\newcommand{\ceil}[1]{\left\lceil #1\right\rceil}
\DeclareMathOperator{\artanh}{artanh}
\DeclareMathOperator{\arcosh}{arcosh}
\newcommand{\doi}[1]{\href{https://doi.org/#1}{\texttt{#1}}}
\newcommand{\preprint}[1]{\href{https://arxiv.org/abs/#1}{arXiv:\texttt{#1}}}
\begin{document}
\thispagestyle{plain}
\begin{center}
{\LARGE\bfseries Local concavity and sharp approximation of\\[3pt]
power--duration curves for flexible loads\par}
\authorline\par
\smallskip
{\small 24 December 2026}
\end{center}

\begin{abstract}
A flexible load offers a constant power reduction for a requested duration.
We ask how accurately finitely many affine pieces can describe the largest
feasible offer without overstating it. Within a fixed calendar interval
starting at $\tau$, the offer is concave in $1/(T-\tau)$ for a class of
convex scheduling models. We interpolate feasible schedules and characterize
the continuous, strictly decreasing coordinates that work for the entire
class. Conversely, finite job systems realize all continuous bounded
nonnegative piecewise affine concave curves with finitely many pieces
on this half-line, after normalization. In a single pool we compute
the sharp local loss for a prescribed power cap. For $n$ initially available jobs of equal size and
power with individual deadlines, we determine the exact worst uniform
losses for divisible and nonpreemptive execution. On a duration window of ratio $R>1$, with $k$
pieces affine in reciprocal duration and $k$ dividing $n$, the respective
losses as fractions of baseline power are
$k^{-1}\tanh(\log R/(4k))$ and $1/k$. A single set of deadlines attains
both. We quantify the ambiguity in nonpreemptive capacity given the
divisible curve, exactly or with bounded error. With integer preemption and unrestricted
population size, the exact worst loss for $k\ge R$ has leading term
$(1-1/R)/k$. For fixed $R$, $k\to\infty$ and $k^2/n\to0$, divisibility and integer
preemption give the same second-order worst loss, while nonpreemptive
execution gives first order. With unrestricted arrivals, even divisible
jobs with positive slack have a worst-case supremum of $1/k$.
\end{abstract}

\noindent{\small\textbf{Keywords.} Demand response, preemptive scheduling,
power--duration curves, one-sided approximation, minimax error.\par}

\section{The service and the approximation problem}\label{sec:intro}

An operator asks for a reduction starting now and lasting a specified
time $T$. At the same initial state a short request and a long request
can involve different bottlenecks. Even two feasible offers can give an
infeasible intermediate offer if the operator interpolates in an
unsuitable time coordinate. A second issue arises when a running job
must finish without interruption. Several jobs can lose the ability to
delay their starts at exactly the same duration.

Fix a horizon $H$, a feasible baseline $b$, a power cap $c\ge b$ outside
the service, and all job and resource data. An offer $p\ge0$ is feasible
if some admissible schedule $\pi$, completing the required work, has
\begin{equation}\label{eq:offer}
 P_\pi(t)\le b(t)-p\quad(0\le t<T),\qquad
 P_\pi(t)\le c(t)\quad(T\le t<H).
\end{equation}
In continuous time these inequalities hold almost everywhere. We write
$\pmax(T)$ for the supremum of feasible offers. We assume zero is feasible at every duration and
the suprema are finite.
The same schedule used for a longer request remains feasible for a
shorter one when only the switch in~\eqref{eq:offer} moves. Thus
$\pmax$ is nonincreasing. The duration and all arrivals are known when
scheduling. A different schedule may be chosen for every request.

For approximation, fix $0<T_-<T_+\le H$, let $q=1/T$ and write
\[
 I=[a,b_1]=[1/T_+,1/T_-],\qquad R=b_1/a=T_+/T_->1 .
\]
We use $b_1$ for the right endpoint to distinguish it from the baseline.
For a nonnegative curve $f$ on $I$ define
\begin{equation}\label{eq:metric}
 e_k(f)=\inf_{\substack{h\in\mathcal S_k(I)\\0\le h\le f}}\,
                 \sup_{q\in I}\big(f(q)-h(q)\big).
\end{equation}
Here $\mathcal S_k$ consists of functions affine on each of at most $k$
disjoint consecutive intervals partitioning $I$. A constant counts as
one piece. Boundary membership is specified, and a singleton consumes a
piece. Jumps between pieces are allowed. Offers are real, even for jobs
running on whole units, since a schedule may deliver more than it offers.
The error includes the actual values at jumps as well as limiting errors.
The budget counts pieces. Bit cost, solver calls and the storage
needed for schedules are separate quantities.

\paragraph{Contributions.}
We first study the effect of the calendar. Theorem~\ref{th:clock}
constructs a feasible schedule from two endpoint schedules, including
the part of the response before the current calendar interval.
Theorem~\ref{th:necessary} gives a converse about coordinates, and
Proposition~\ref{pr:patch} gives a bounded coordinate for a particular
finite network. We then fix the calendar during the service and vary
only execution rules. Theorems~\ref{th:exact} and~\ref{th:pre}
quantify the effects of the population size and of interruptibility.
Theorem~\ref{th:bridge} identifies the sharp approximation loss inside
a single calendar cell, using an explicit realization of concave curves.
Theorem~\ref{th:cap} determines the exact effect of a prescribed power cap.
Proposition~\ref{pr:inverse} quantifies lost information even without
any compression, and Proposition~\ref{pr:active} exhibits the different
rates under binding recovery limits.
Example~\ref{ex:grid} reverses the ranking for a particular population.
Theorem~\ref{th:many} allows unrestricted arrivals.

\subsection{Related work}\label{sec:lit}
Evans, Tindemans and Angeli characterize feasible discharge requests for
energy-limited fleets and evaluate a fixed-duration pulse
\cite[Theorem~1 and Sec.~IV-C]{evans}. Their later work incorporates
recovery through discharge, loss and recovery curves \cite{recovery}.
Plaum, Rosin and AhmadiAhangar \cite{plaum} construct aggregate
power--duration curves. For thermostatic loads, the interval property
at a fixed holding time and an inner approximation of the reach-and-hold
set appear in \cite[Propositions~1 and~2]{tcl}. The interpolation here
relates different holding times. It requires a specific restriction on
the information about the schedule retained across calendar intervals.

For computing loads, Takci, Day and Qadrdan \cite[Sec.~IV, Eq.~(45)]{takci}
vary duration for a specified power deviation with thermal states and
a recovery window. Su, Du and Wang \cite[p.~3, ``Sustained Power Reduction'']{su} optimize the
length of a continuous reduction at fixed magnitude. Sun et al.\
\cite[Eq.~(23) and Fig.~7]{sun} already define a maximum sustained
regulation power at fixed duration, use nonpreemptive jobs, and report
a staircase and rebound. We use the same type of service metric and
study its shape and best safe description under explicit execution rules.

Alizadeh et al.\ distinguish interruptible consumption from delayed
activation of a prescribed profile \cite[preprint, Eqs.~(22)--(23)]{alizadeh}.
Dahlin and Jain \cite[preprint, Theorem~4]{dahlin} show how to
implement a relaxed allocation in a replicated economy by assigning
fractions of each type to legal start times. In our divisible model
a single job may change its rate after starting. The distinction
survives replication. Section~\ref{sec:models} gives an explicit gap.

In communications, the maximum departure curve in
\cite[preprint, Lemma~1]{ozel} links achievable throughput to a time
horizon with changes at exogenous events. Here the promised reduction
must hold at every time, including on the common prefix of two services.
The scalar equivalence of concavity of $sV(s)$ and $V(1/z)$ is
classical harmonic--arithmetic concavity
\cite[Theorem~2.4(7)]{anderson} \cite[Lemmas~2.1 and~2.3]{baloch},
also a perspective identity \cite[Sec.~3.2.6]{boyd}. Our scheduling tools
include network flows \cite{shioura} and the wrap-around rule \cite{mcn}.
Other comparisons of execution rules address peak minimization
\cite[Theorem~1]{ranjan} and relaxation costs \cite[Theorems~1--2]{davoudi}.
Here the loss concerns the description of the solved service boundary.

On the approximation side, classical work treats free knots, chords
and supporting lines \cite{gav,bhr,rote}. In particular the discussion
after Corollary~1 in Rote's report \cite{rote} gives the offline
length-times-slope-span bound for $k+1$ nodes. A closely related
quantity is the first-order loss of a discrete distribution. Takazawa
\cite[Theorems~3.6, 4.2 and~4.4]{taka} studies consecutive grouping and
the number of breakpoints for a prescribed error. In the absence of
recovery caps the nonpreemptive curve is an empirical distribution
function in reciprocal duration, with zero-slack jobs treated separately.
One-sided approximation in Kolmogorov distance already has support-size
bounds and optimal algorithms \cite{trim,cohen}. We count intervals in
a bounded window and allow arbitrary affine pieces. The finite
population and the ability to realize simultaneous worst cases matter
for this comparison.

There is also a rank interpretation. Ferragina and Vinciguerra
\cite[Definitions~1--2]{pgm} impose an error bound for all keys in a
query universe. Indeed, for a staircase $g$, the band $g-d\le h\le g$
is equivalent to $|h+d/2-g|\le d/2$. One must still account for
nonnegative offers, jump conventions and the class of rank functions
realized by the jobs. Ferragina and Lari \cite[preprint, Theorems~6
and~8]{lari} study storage in bits for piecewise linear descriptions.
We make no bit-complexity claim.

Denkta\c{s} \cite[Theorem~1 and Section~5]{denktas} gives a sharp count
for \emph{relative} approximation and uses the same change of coordinates
for concave costs on a bounded interval. Section~\ref{sec:relative}
identifies the transformation and quantifies the gap to the additive
criterion~\eqref{eq:metric}, which uses a fixed physical rating and
allows zero capability.

\section{Concavity on a fixed calendar interval}\label{sec:clock}

Let $0=\tau_0<\dots<\tau_M=H$ be a fixed calendar. Within cell $j$
each ordinary control belongs to a convex set $O_j$ of rate vectors.
During service the pair of a rate vector and an offer belongs to a
convex set $A_j\subseteq O_j\times[0,\infty)$, downward closed in the
offer. The control vector includes every rate whose integral appears
in a constraint. All remaining restrictions require the vector of
\emph{totals over the original calendar cells} to belong to a fixed
convex set $K$, independent of $T$ and $p$. Each phase of a cell
may be replaced by its average, and that average is implementable for
the entire phase. In particular a partially covered cell contributes
one sum of two integrals to $K$. These hypotheses cover multiple linear
resources, job-specific efficiencies and a fixed-clock energy budget
with a convex epigraph variable. They need verification if rates are
obtained by relaxing discrete configurations.

\begin{theorem}[Local reciprocal time]\label{th:clock}
Fix a cell $[\tau,\tau+\Delta)$. For $0<s\le\Delta$ write
$V(s)=\pmax(\tau+s)$. Then $sV(s)$ is concave in $s$, and
\[
 G(z)=V(1/z),\qquad z\in[1/\Delta,\infty),
\]
is nondecreasing and concave. Two feasible endpoint offers ordered
nonincreasingly in $s$ admit an explicit feasible interpolation along
their chord in $z$.
\end{theorem}
\begin{proof}
Monotonicity follows from inclusion of the active controls in $O_j$,
since all totals are unchanged when a service is shortened.
Take $s_1<s_2$ with feasible $p_1\ge p_2$. For $0<\alpha<1$ set
\[
 s=\alpha s_1+(1-\alpha)s_2,\qquad
 \lambda=\frac{\alpha s_1}{s},\qquad
 \bar p=\lambda p_1+(1-\lambda)p_2 .
\]
The identity $1/s=\lambda/s_1+(1-\lambda)/s_2$ gives the requested
chord. On complete cells before the current one use weights
$\alpha,1-\alpha$. The resulting pair can support $\bar p$, because
\begin{equation}\label{eq:prefix}
 \alpha p_1+(1-\alpha)p_2-\bar p
  =\frac{\alpha(1-\alpha)}s(s_2-s_1)(p_1-p_2)\ge0 .
\end{equation}
This is where downward closure and the order of the offers enter.

Let $x_i,y_i$ denote the rates in the active and ordinary phases of
the current cell. Use the rates
\begin{equation}\label{eq:mix}
 x=\lambda x_1+(1-\lambda)x_2,\qquad
 y=\frac{\alpha(\Delta-s_1)y_1+(1-\alpha)(\Delta-s_2)y_2}
          {\Delta-s}.
\end{equation}
Omit all terms with zero length, and omit $y$ if there is no ordinary
phase. Convexity puts $(x,\bar p)$ in the active set and $y$ in the
ordinary set. The new total $sx+(\Delta-s)y$ is the
$\alpha,1-\alpha$ combination of the original totals. Use these latter
weights on all later cells as well. Thus the entire vector of totals lies
in $K$ and $\bar p$ is feasible.

To cover also suprema that are not attained, choose
$p_i=(V(s_i)-\eps)_+$ with a common $\eps>0$.
Feasibility at zero and downward closure give ordered feasible offers.
Letting $\eps\downarrow0$ in $sV(s)\ge s\bar p$ proves concavity
of $sV(s)$. For any desired weight $\lambda$ in reciprocal time take
$\alpha=(\lambda/s_1)/(\lambda/s_1+(1-\lambda)/s_2)$.
This proves concavity of $G$ directly. Equivalently $G$ is the
perspective $z[(1/z)V(1/z)]$ of the concave function $sV(s)$.
\end{proof}

The construction uses different weights on the common prefix and the
partial cell. For example, take a two-unit time cell with one preceding
unit. Require the curtailment energy in these three time units to equal
the energy restored in a subsequent one-unit cell of capacity one. Use the minimum
curtailment rate required throughout each service, zero until the recovery
cell and full recovery in that cell.
The offers $1/2$ and $1/3$ for offsets $1$ and $2$ exhaust the budget.
Averaging the two phase rates with the same weight $1/2$ at offset
$4/3$ spends $35/36$. The averaged recovery is still one, so energy balance fails. Equations~\eqref{eq:prefix}--\eqref{eq:mix} spend exactly one and
still support $5/12$. The baseline of zero reduction and zero recovery is also feasible.

\begin{theorem}[Which coordinates work for every instance?]\label{th:necessary}
Let $w=\psi(s)$ be continuous and strictly decreasing on $(0,\Delta]$,
with range $J$. The curve $w\mapsto V(\psi^{-1}(w))$ is concave for
every model above if and only if $w\mapsto1/\psi^{-1}(w)$ is concave
on $J$. No such universal coordinate has bounded range. Within the
family $1/(T-u)$ with a positive denominator throughout the cell,
only $u=\tau$ works universally.
\end{theorem}
\begin{proof}
Sufficiency follows by composing $G$ with the indicated concave map,
using monotonicity of $G$. For necessity let $0<h<\Delta$. Use a unit
pool and a baseline of one until $\tau+\Delta$ and zero afterwards.
A job released at $\tau$ requires $\Delta-h$ work by $\tau+\Delta$.
A second job available from zero needs $\tau+h$ work by
$2(\tau+\Delta)$. Both have rate limit one. The baseline is feasible
by giving the first job its required time in the current cell and the
remainder to the second. During service the first job can receive at
most $\Delta-sp$ in its window. The bound is attainable in the sense
of feasibility whenever $sp\le h$ and $p\le1$, by moving the second
job entirely past $\tau+\Delta$. Thus
\begin{equation}\label{eq:test}
 V(s)=\min\{1,h/s\}.
\end{equation}
On any compact subinterval of $J$ choose $h$ smaller than the least
corresponding $s$. Division by $h$ gives the necessary concavity there.
This proves it on $J$. An increasing finite concave function cannot
diverge to $+\infty$ at a finite right endpoint, by the upper bound
from a secant to its left. Yet $1/s$ diverges at zero. Finally $u\le\tau$
is required for positivity, and
$1/s=w/(1-(\tau-u)w)$ is strictly convex for $u<\tau$.
\end{proof}

\begin{example}[One delayed arrival]\label{ex:arrival}
Take $\tau=1,\Delta=3,h=1$ in~\eqref{eq:test}. The second job may
even be due at time 6. On $2\le T\le4$ the optimal offer is $1/(T-1)$,
which is $f(q)=q/(1-q)$ in global reciprocal time.
The endpoint chord overstates the capability at every interior point.
In fact
\[
 e_k(f)=\frac{(\sqrt{2}-\sqrt{4/3})^2}{k^2}
 \quad\text{on }[1/4,1/2].
\]
On $[u,v]$ the maximum of the chord minus $f$ occurs at
$1-\sqrt{(1-u)(1-v)}$ and equals
$((1-v)^{-1/2}-(1-u)^{-1/2})^2$. Any safe affine line with endpoint
loss at most $d$ lies above the chord minus $d$, so $d$ is at least
this maximum. This argument also uses the one-sided limits if a piece
excludes an endpoint. Partitioning uniformly in $(1-q)^{-1/2}$ and
subtracting the common maximum from each chord attains the bound.
The result is nonnegative since even the one-piece error is below $1/3$.
One affine piece is exact in local reciprocal time.
\end{example}

\begin{example}[A deadline without a new arrival]\label{ex:deadline}
In a unit pool two rate-one jobs ready at zero require 1 and 3 units
by times 2 and 6, respectively. The baseline serves them in that
order until time 4. For $1\le T\le4$, an offer $p\le1$ leaves
$2-p\min(T,2)$ units by time 2 and $6-pT$ by time 6. These capacities
must cover 1 and 4 units, respectively, and serving the earlier
deadline first suffices. Hence $f(q)=\max(1/2,q)$ on $[1/4,1]$.
At $q=1/2$ the endpoint chord is $1/6$ above $f$. A concave minorant
with endpoint losses at most $e$ is at least the chord minus $e$.
Its loss must therefore be at least $1/6$ somewhere. The chord
shifted down by $1/6$ attains the bound. Allowing two-sided error
gives the sharp value $1/12$ by the same argument. Extra pieces
under a global concavity constraint cannot remove this discrepancy.
\end{example}

Three small examples isolate distinct steps. Each uses a reduction
variable $x(t)\in[0,1]$, with $x\ge p$ during service unless indicated.

\paragraph{A linear state can retain timing information.}
On $[0,2]$ let $\dot u=x,\ \dot v=u$, with zero initial states and
$v(2)\le1$. Minimizing $v(2)$ at a given offer gives
$x=p$ during service and zero afterward. Therefore
\[
 \pmax(T)=\min\{1,(2T-T^2/2)^{-1}\}.
\]
At $z=1/2,3/4,1$ the values are $1/2,9/16,2/3$.
The middle point falls below the chord by $1/48$. The terminal state
contains $\int_0^2(2-t)x(t)\,dt$, which cannot be recovered from the
unweighted total over the cell.

\paragraph{Convexity of individual slices.}
If the active constraint is $p\le x^2$ and $\int_0^2 x(t)\,dt\le1$,
the controls at each fixed $p$ form an interval. The joint set is
nonconvex. On $1\le T\le2$, $G(z)=z^2$, giving a midpoint gap $1/16$.

\paragraph{Exact tracking.}
Use a prefix of length one and a cell of length two. Let $X_0,X_1$
be the respective totals of $x$ and impose $X_1\le (1+X_0)/2$.
Requiring $x=p$ during service forces $X_0=p$ and $sp\le(1+p)/2$.
Taking $x=0$ afterwards attains the limit. For $1\le s\le2$ the
curve is $z/(2-z)$, with midpoint gap $1/15$ on $[1/2,1]$.
With overdelivery one can take $X_0=1$, giving $G(z)=z$ there.

\section{A finite resource pool and the endpoint at infinity}\label{sec:network}

Consider divisible jobs of work $w_i$ and rate limits $u_i(t)$, zero
outside their release--deadline windows. The only joint resource is the
sum of the processing rates, measured in the same units as power.
All data $u_i,b,c$ are nonnegative and constant on each of finitely
many calendar cells. Jobs may migrate and be preempted at no cost.
For a job subset $J$ put
\[
 h_J(t)=\min\{c(t),\sum_{i\in J}u_i(t)\},\qquad
 a_J(t)=b(t)-h_J(t),\qquad
 D_J=\int_0^H h_J(t)\,dt-\sum_{i\in J}w_i .
\]
Feasibility of the baseline implies $D_J\ge0$. A threshold $a_J$
may be negative.

\begin{lemma}[A cut test]\label{lem:cut}
An offer $p\ge0$ is feasible if and only if
\begin{equation}\label{eq:cut}
 \int_0^T [p-a_J(t)]_+\,dt\le D_J
 \qquad\text{for every }J,\quad\text{including }\varnothing .
\end{equation}
\end{lemma}
\begin{proof}
The empty subset ensures $b-p\ge0$ during service. Split the calendar
also at $T$. The source-to-job capacities are $w_i$. In a phase of
length $\ell$ the job-to-phase capacities are $\ell u_i$, and the
phase-to-sink capacity is $\ell v$ with $v=b-p$ in service and $v=c$
otherwise. This is a time-interval scheduling network
\cite{horn,shioura}. For job nodes $J$ on the source side, each phase
node contributes the smaller of $\ell v$ and $\ell\sum_{i\in J}u_i$.
By max-flow min-cut the total work can pass exactly when the resulting
service for every subset covers its work. The reduction from $h_J$ in
service equals $[p-a_J]_+$. A full flow is implemented at constant rates
within phases.
\end{proof}

\begin{corollary}[Jumps at calendar boundaries]\label{co:zero}
At any internal calendar boundary $\tau>0$ with right cell $j$,
\begin{equation}\label{eq:right}
 \pmax(\tau+)=\min\{\pmax(\tau),\ \min_{J:D_J=0} a_{Jj}\},
\end{equation}
where $a_{Jj}$ is the right-cell value. In particular a jump requires
a zero-slack cut that actually tightens the bound.
\end{corollary}
\begin{proof}
Zero-slack cuts require $p\le a_{Jj}$ as soon as any positive part of
cell $j$ is covered. Conversely choose any nonnegative $p$ strictly
below the right side. Each cut with $D_J>0$ is strict at $\tau$.
Indeed if tight, its integrand would be positive on a set of positive
measure, so no larger offer could be feasible at $\tau$.
The finitely many strict inequalities persist for a small positive
extension. If the right side is zero, feasibility at zero suffices.
\end{proof}

For instance, a unit pool has a unit job with window $[0,3)$ and
a unit job with window $[1,2)$, each rate-limited by one. Take
$b=1$ until 2 and zero thereafter, and $c=1$. At $T=1$ the first
job can move to $[2,3)$, giving $\pmax=1$. For $1<T\le2$ the second
job forces $\pmax=0$. Thus $T=\tau$ belongs to the preceding cell for
description purposes.

\begin{proposition}[A bounded coordinate for a given network]\label{pr:patch}
Fix a cell of length $\Delta$ and let $C=\max c>0$. Let $\beta$ be
the minimum of $\Delta$, all positive lengths of preceding cells and
all positive $D_J/C$, ignoring empty lists. Define
\begin{equation}\label{eq:patch}
 w(s)=
 \begin{cases}
  4/(\beta+s)-1/\beta,&0<s\le\beta,\\
  1/s,&\beta\le s\le\Delta .
 \end{cases}
\end{equation}
The curve $V$ in coordinate $w$ is nondecreasing and concave on the
bounded interval obtained by adjoining $w(0+)=3/\beta$ with value
$V(0+)$. Its inward endpoint slopes are finite.
\end{proposition}
\begin{proof}
In~\eqref{eq:cut} expand the sum of positive parts as the maximum
over subsets of terms. For a fixed $J$ and a subset $B$ of preceding
cells of lengths $\ell_l$, put
$m=\sum_{l\in B}\ell_l$,
$A=D_J+\sum_{l\in B}\ell_l a_{Jl}$ and $a_0=a_{Jj}$.
Excluding and including the partial cell give the upper bounds
\begin{equation}\label{eq:branch}
 A/m\quad(m>0),\qquad a_0+\frac{A-ma_0}{m+s}.
\end{equation}
If $A-ma_0<0$ the second is dominated by the first. The remaining
second bounds are concave and nondecreasing in $1/s$, since
$1/(m+s)=z/(1+mz)$.

For $s\le\beta$, a second bound with $m=0,D_J>0$ is redundant
because $p\le b_j$ implies $s[p-a_0]_+\le sC\le D_J$.
The bound $p\le b_j$ remains through $J=\varnothing$.
With $m=0,D_J=0$ the bound is constant. Otherwise $m\ge\beta$ and,
putting $z'=1/(\beta+s)$, we have
$1/(m+s)=z'/(1+(m-\beta)z')$. This is concave in $z'$ and hence
in the first coordinate in~\eqref{eq:patch}. Minima preserve concavity.
At $s=\beta$ both coordinate formulas agree in value and derivative.
In the original $z$ coordinate the one-sided slopes are ordered by
concavity. The change to $w$ has derivative one with respect to $z$
there, so the order persists at the join. All remaining branches are
smooth with finite slopes up to their respective endpoints, and their
number is finite. The limiting value at zero is the minimum of the
retained limits.
\end{proof}

The parameter $\beta$ can be very small and its definition can involve
exponentially many cuts. This proposition proves existence. The
interpolation in~\eqref{eq:mix} is certified for $1/s$. Chords in the
modified coordinate may require reconstruction of schedules by a flow
calculation.

\paragraph{From concavity to a safe certificate.}
For a concave curve on a compact interval of length $L$ with finite
inward slope drop $D$, an adaptive $k$-piece chord interpolant has loss
at most $LD/(4k^2)$ \cite{rote}. Here is an argument that handles atoms
at knots. A subinterval of length $\ell$, inward slopes $m_1\ge m_2$
and chord slope $m$ has gap at most
$\ell(m_1-m)(m-m_2)/(m_1-m_2)\le\ell(m_1-m_2)/4$ by its two supports.
Equal slopes give zero. For $D>0$, let $\mu$ be the slope-drop measure
on the open domain. Take the $j/k$ quantiles, $1\le j<k$, of
$dx/(2L)+\mu/(2D)$, merge repetitions and add the endpoints.
The open interval between consecutive retained knots has mass at most
$1/k$, since an interval of larger mass would contain a quantile in
its interior. Hence $\ell(m_1-m_2)\le LD/k^2$. The case $D=0$ is affine.
For multiple cells these bounds use separate budgets, and jumps require
specified boundary membership. Neither the number of cells nor the
slope drops are controlled by concavity alone.

\section{One population under three execution rules}\label{sec:models}

There are $n$ jobs, all ready and unstarted at zero. Each needs $H_0$
units of work, can run at rate at most one, and is due at $H_0+s_i$,
where $0\le s_i\le H_0$. The baseline runs all jobs at unit rate on
$[0,H_0)$ and is then idle. There are $n$ units before $H_0$.
During $[H_0,2H_0)$ at most $r\in\{1,\ldots,n\}$ units may operate
at once and the total recovery work is bounded by $B\ge0$.
We consider $T\le H_0$. Each unit has the same incremental power.
Express the maximum offer $m$ in units of that power and put
$f_\nu(q)=m_\nu(1/q)/n$ for each execution rule $\nu$.

\begin{proposition}[Exact service boundaries]\label{pr:rates}
Put the slacks in increasing order $s_{(1)}\le\dots\le s_{(n)}$ and
write $S_j=\sum_{i=\max(1,j-r+1)}^j s_{(i)}$, with $S_0=0$.
For $q=1/T$ the three boundaries are
\begin{align}
 m_{\F}(T)&=\min\big\{Bq,\ \min_{0\le j\le n}(n-j+S_jq)\big\},
    \label{eq:fluid}\\
 m_{\PR}(T)&=\floor{m_{\F}(T)},\label{eq:pre}\\
 m_{\NP}(T)&=\min\big\{\#\{i:s_i\ge T\},\ r,\ \floor{Bq}\big\}.
    \label{eq:np}
\end{align}
The first rule permits divisible rates. The second permits zero-cost
preemption and migration, with each job either off or at unit rate.
The third requires uninterrupted full-speed execution after a job starts.
\end{proposition}
\begin{proof}
For a divisible job let $y_i$ be its deficit in the service interval.
Then $0\le y_i\le T$. Its actual recovery work is at least $y_i$ as
it cannot speed up between $T$ and $H_0$. One can discard excess
recovery work and make every job run at full speed in $[T,H_0)$.
Conversely, given feasible recovery volumes $y_i$, run at $1-y_i/T$
during service and at full rate until $H_0$. Thus the largest offer is
the largest total recovery volume divided by $T$.

Connect a source to each job with capacity $T$, and each job to each
eligible recovery interval with capacity equal to its length. Such
intervals are delimited by the slacks. Connect each interval to a sink
with capacity $r$ times its length. The minimum cut for job set $J$
on the source side has capacity
\[
 (n-|J|)T+\int_0^{H_0}\min\{r,\#\{i\in J:s_i\ge u\}\}\,du .
\]
The integral sums the largest $\min(r,|J|)$ slacks in $J$, by
integrating their indicators. At cardinality $j$ it is minimized by
the $j$ smallest slacks of the full population. Trimming the total
flow to $B$ if necessary proves~\eqref{eq:fluid}.

Under preemption the greatest feasible reduction is integer-valued,
since instantaneous power is integer-valued. Set $d=\floor{m_{\F}(T)}$.
Trim the recovery flow to $dT$. Fill $d$ rows of pause time, each of
length $T$, with the resulting volumes $y_i$ in sequence, wrapping to
the next row when needed \cite{mcn}. A split job has its second part
ending no later than its first part starts, since $y_i\le T$.
Exactly $d$ distinct jobs pause at each time. Apply the same construction
to the assigned work in each recovery interval using $r$ rows, leaving
unused capacity idle. The arc capacities exclude simultaneous processing
of a job on two units. This proves~\eqref{eq:pre}, including $d=0$.

Without preemption, no job started before $T$ can finish strictly
before $T$. Since the population is finite, an integer reduction of
$d$ requires at least $d$ starts at or after $T$. Each such job has
$s_i\ge T$ and starts no later than $H_0$, so all of them run on
$[H_0,H_0+T)$. They require $d\le r$ and $dT\le B$.
Starting $d$ eligible jobs at $T$ and the others at zero attains the
largest such $d$.
\end{proof}

The condition $s_i\le H_0$ is essential for the common overlap
argument. With $H_0=T=1$, two jobs of slacks 1 and 2, and a recovery
capacity of one extended through time 3, starts at 1 and 2 shed both
units with $B=2$. Also, with $s_i=(1-\eta)T$ for every job,
$0<\eta<1$, $r=n$ and $B=nH_0$, one has $f_{\F}=1-\eta$ and
$f_{\NP}=0$ at the queried duration. This is a relaxation gap at
one query, distinct from the error in~\eqref{eq:metric}.

A loss of information can occur before any approximation. For two
populations with the same $n,H_0,r,B$, write $m_\nu^{(1)},m_\nu^{(2)}$ for
their offers. Define the ambiguity in units of job power by
\[
 \mathcal D=\sup_{\substack{s^A,s^B\in[0,H_0]^n\\
                m_{\F}^{(1)}=m_{\F}^{(2)}\ {\rm on}\ (0,H_0]}}
  \ \sup_{0<T\le H_0}|m_{\NP}^{(1)}(T)-m_{\NP}^{(2)}(T)|.
\]
The two integer preemptive curves automatically agree.

\begin{proposition}[Ambiguity after changing the execution rule]\label{pr:inverse}
For $B=0$, or for $r=n$ and $B\ge nH_0$, one has $\mathcal D=0$.
In all other cases $\mathcal D=r-1$, with attainment.
\end{proposition}
\begin{proof}
A difference of $r$ would require values $r$ and zero at the same
$T$, so $B\ge rT$. All slacks of the population with zero offer would then be
strictly below $T$, giving $S_n<rT$ and hence $m_{\F}<r$. This
contradicts equality of the divisible curves. The bound $r-1$ follows
by integrality, and covers $r=1$. When $B=0$ all offers vanish.
For $r=n$, $B\ge nH_0$, put $M(q)=m_{\F}(1/q)=\sum_i\min(1,qs_i)$.
Then $M(q)-qM'_+(q)$ counts exactly the jobs with $qs_i\ge1$, even
at ties, and determines the nonpreemptive curve.

Suppose $r=n\ge2$ and $0<B<nH_0$. Choose $T_*$ strictly above $B/n$
and at most $\min(H_0,B/(n-1))$. Give all jobs slack $B/n$ in one
population and $T_*$ in the other. Both divisible curves equal
$\min(n,B/T)$. Their nonpreemptive values at $T_*$ are zero and $n-1$.

Finally take $2\le r<n$ and $0<T_*\le\min(H_0,B/r)$ with $B>0$.
Put $L=(r-1/n)T_*$. Give every job in population 1 slack $L/r$.
Give $r-1$ jobs in population 2 slack $T_*$ and the rest $(1-1/n)T_*$.
For both populations $S_n=L$ and $S_j\ge jL/n$ for all $j$.
Indeed for $j\le r$ each slack is at least $L/n$, and for
$r<j<n$ one has $S_j\ge r(1-1/n)T_*\ge jL/n$.
Thus the intermediate lines in~\eqref{eq:fluid} are at least the
corresponding convex combinations of $n$ and $Lq$. Both curves equal
$\min(n,L/T)$ and the budget is slack. At $T_*$ the nonpreemptive
offers are zero and $r-1$.
\end{proof}

For example, let $n=3,\ H_0=4,\ r=2,\ B=8$. The lists $(2,2,4)$
and $(2,3,3)$ even have the same total slack. Their $S_j$ for
$j=1,2,3$ are $(2,4,6)$ and $(2,5,6)$. Both give $\min(3,6/T)$.
At $T=3$ their uninterrupted offers are 1 and 2. At $T=4$ they are
1 and 0. A rule required to be safe for both cannot distinguish
these offers from the complete divisible curve. This ambiguity
persists with unlimited storage of that curve.

\subsection{How accurately must the divisible curve be known?}
\label{sec:precision}
Write $F(t)=m_{\F}(t)/n$ and $N(t)=m_{\NP}(t)/n$ in duration units.
When $r=n$ and $B\ge nH_0$, summing $\min(t,s_i)$ gives
\[
 tF(t)=\int_0^t N(v)\,dv .
\]
Thus $N(t)$ is the left derivative of $tF(t)$. In reciprocal time a
positive slack contributes the distribution function of a uniform
variable on $[0,1/s_i]$. Recovering the mixing distribution by
$f_{\F}(q)-q(f_{\F})'_+(q)$ is the classical inversion
in \cite[Eqs.~(1.1)--(1.2)]{bw}. Zero slacks contribute nothing at
finite $q$. This inversion need not recover the actual deadlines
under recovery limits, as Proposition~\ref{pr:inverse} shows.

Suppose all we know is a common safe report $h$ within $\eps$ of
the true $F$ uniformly on $(0,H_0]$. Two populations admit such a
report if and only if $\|F_A-F_B\|_\infty\le\eps$, by using their
minimum. No particular encoding rule or optimality of $h$ is assumed. For any
$r$ and $B>0$, every $0<\eps<1$
allows a difference of $r/n$ in $N$, the largest possible. Choose
$0<t_*\le\min(H_0,B/r)$. Give every job slack $t_*$ in one
population and $(1-\eps)t_*$ in the other. For common slack $s$ in
this pair, $F(t)=\min(1,rs/(nt))$ by~\eqref{eq:fluid}. The distance is
$\eps$, attained at $t=rt_*/n$. The smaller curve uses at most
two affine pieces in $1/t$.
At $t_*$ the uninterrupted offers are $r/n$ and zero.

\begin{proposition}[An interval without slack thresholds]\label{pr:margin}
Let $r=n$, $B\ge nH_0$ and $0<\ell<t_*<u\le H_0$. Neither population
has slacks in $(\ell,u)$. Put $\rho=(u-\ell)/(u+\ell)$. For any
$d\in\{0,1/n,\ldots,1\}$ the minimum distance $\|F_A-F_B\|_\infty$
subject to $N_A(t_*)-N_B(t_*)=d$ is
\begin{equation}\label{eq:mod}
 D(d)=\max\{\rho d,\ d-\ell/u\}.
\end{equation}
The minimizing pair admits a common safe report within $D(d)$ using
at most three pieces affine in $1/t$.
\end{proposition}
\begin{proof}
Put $W(t)=t(F_A(t)-F_B(t))$. Its slope on $(\ell,u)$ is $d$, so
$d(u-\ell)=W(u)-W(\ell)\le (u+\ell)\|F_A-F_B\|_\infty$.
Also $F_A(u)\ge N_A(t_*)$ and $F_B(u)\le N_B(t_*)+\ell/u$.

For attainment give every job in B slack $\ell$. Set
$z=\min\{1-d,\rho d\}$. In A give a fraction $d$ slack $u$ and
the rest slack $y=\ell(1-z/(1-d))$, taking $y=0$ when $d=1$.
The differences at $\ell$ and $u$ are $-z$ and
$d(1-\ell/u)-z\ell/u=D(d)$. Before $\ell$ the difference lies in
$[-z,0]$, between the endpoints it is affine in $1/t$, and past $u$
it scales as $u/t$ times its value at $u$. The common minimum is
$\min\{1,d+(1-d)y/t,\ell/t\}$, proving the claim.
\end{proof}

Hence the largest indistinguishable difference for tolerance $\eps$
is $\floor{n\min(1,\eps/\rho,\eps+\ell/u)}/n$. Only the two endpoints
were needed for the lower bound. The same formula holds on any
observation window containing them. For a two-sided observation with
uniform error $\eps$, replace $\eps$ by $2\eps$ in this formula when
there is no piece budget, since the midpoint then serves both populations.

For example, take $H_0=4$, $n=r=3$, $B=12$ and $(\ell,t_*,u)=(2,3,4)$.
The first possible difference of one job requires $D(1/3)=1/9$.
The lists $(5/3,5/3,4)$ and $(2,2,2)$ give $F_A-F_B=-1/9$ at 2
and $1/9$ at 4. At 3 the uninterrupted offers differ by one job.
A common safe report with error strictly below $1/9$ therefore
identifies the count at 3, even without a prescribed reconstruction
algorithm. Equality no longer suffices. The assumption that the open
interval is free of slacks is essential to this inference.

\section{Exact worst losses for a finite population}\label{sec:minimax}

Fix $H_0$ and $0<T_-<T_+\le H_0$. Define
\begin{equation}\label{eq:outer}
 E_\nu(n,k,R)=\sup_{\substack{s_i\in[0,H_0],\,1\le r\le n,\ r\ \mathrm{integer}\\
                             0\le B\le nH_0}} e_k(f_\nu).
\end{equation}
A budget larger than $nH_0$ has no effect. We show that for each rule
the worst loss depends on the window only through $R$.

\begin{lemma}[Integer intercepts and effective slacks]\label{lem:int}
On the positive $q$-axis, extend~\eqref{eq:fluid} algebraically.
Then $f_{\F}$ is nondecreasing, concave and bounded by one. It can be
written as
\begin{equation}\label{eq:rep}
 f_{\F}(q)=\frac1n\sum_{i=1}^n\min(1,q\,\sigma_i)
 \qquad\text{with }\sigma_i\ge0.
\end{equation}
The $\sigma_i$ need not be the actual slacks. On $I$ they can be
capped at $T_+$. Conversely, any list in $[0,T_+]^n$ is realized
simultaneously by~\eqref{eq:rep} and
$f_{\NP}(q)=n^{-1}\#\{i:q\sigma_i\ge1\}$ using the same jobs with
$r=n$ and $B=nH_0$.
\end{lemma}
\begin{proof}
Every line of $n f_{\F}$ has a nonnegative integer intercept and
nonnegative slope. The envelope starts at zero and ends in a constant
no larger than $n$. At a positive kink $x$ the intercept increases by
$x$ times the slope drop, a positive integer $m_x$. The sum of these
integers is the final constant. Put $m_x$ copies of $1/x$ in the list
and fill the remaining positions with zero. Both sides of~\eqref{eq:rep}
agree at the origin and have identical slope drops and terminal slope
zero. On $I$ each term with $\sigma_i\ge T_+$ is already saturated.
For the converse, uncapped recovery permits each job independently to
restore $\min(T,\sigma_i)$ units. Equation~\eqref{eq:np} gives the
second representation.
\end{proof}

Thus the sets of fluid and integer preemptive curves on $I$ coincide
with those obtained from unrestricted recovery after changing slacks.
Rescaling each capped slack by $1/T_+$ and the argument by $T_+$
leaves the product unchanged. This explains the dependence on $R$ in
these two classes. The joint statement about actual deadlines below
uses the same original slacks under all three rules.

\begin{theorem}[Finite population and simultaneous attainment]\label{th:exact}
For $1\le k\le n$ let $m_1,\ldots,m_k$ be positive integers summing to
$n$ and differing by at most one. There is a unique
$d\in(0,\min_i m_i)$ satisfying
\begin{equation}\label{eq:root}
 4\sum_{i=1}^k\artanh(d/m_i)=\log R .
\end{equation}
Then
\begin{equation}\label{eq:exact}
 E_{\F}(n,k,R)=d/n,\qquad
 E_{\NP}(n,k,R)=\frac{\floor{n/k}}{n}.
\end{equation}
The two maxima are attained by the same population, with no recovery
bottleneck. In particular, if $k$ divides $n$,
\begin{equation}\label{eq:equal}
 E_{\F}(n,k,R)=\frac1k\tanh\!\left(\frac{\log R}{4k}\right),
 \qquad E_{\NP}(n,k,R)=\frac1k .
\end{equation}
If $k>n$ both errors vanish.
\end{theorem}

The following two facts are used in the proof. For a continuous concave
$f\ge0$ let $C_{uv}$ denote its chord on
$[u,v]$, and define $J(u,v)=\max_{[u,v]}(f-C_{uv})$ when $u<v$,
with $J(u,u)=0$.

\begin{lemma}[Certificates on intervals]\label{lem:interval}
The least safe affine loss on $[u,v]$ is $J(u,v)$. If $e_k(f)=e>0$
there is a partition $a=t_0<\cdots<t_k=b_1$ with
$J(t_{i-1},t_i)\ge e$ for every $i$. Conversely, $k$ consecutive
positive-length intervals with disjoint interiors and gaps at least $d$
force $e_k(f)\ge d$.
\end{lemma}
\begin{proof}
An affine minorant is bounded above by the chord, which is itself safe.
Continuity of $f$ gives the same bound from inside any half-open piece.
Thus $J$ is monotone under inclusion and is continuous in both endpoints
by the chord parametrization $(1-\lambda)u+\lambda v$, $0\le\lambda\le1$.
The infimum in~\eqref{eq:metric} is the least maximum chord gap on
partitions into at most $k$ intervals. It is attained by compactness
if repeated endpoints are allowed and then removed.

For $0<t<e$ start from $a$ and successively go as far right as a
gap at most $t$ permits. Each step advances by continuity, and $k$
steps cannot cover the window. Thus each of the $k$ gaps equals $t$.
Extend the last interval to $b_1$ and pass to a convergent subsequence
of partitions as $t\uparrow e$. A collapsed interval would have zero
gap. For the converse, at most $k-1$ distinct internal boundary
locations can be used. One of the $k$ open interiors is free of such
locations. On that interior the affine restriction, extended by
limits, has loss at least $d$.
\end{proof}

\begin{lemma}[One capped rate]\label{lem:hinge}
For $\phi_x(q)=\min(1,q/x)$ and $0<u<v$, the chord gap vanishes
unless $u<x<v$. In the latter case it is
\begin{equation}\label{eq:gap}
 J_{\phi_x}(u,v)=\frac{(x-u)(v-x)}{x(v-u)}
 \le \frac{\sqrt v-\sqrt u}{\sqrt v+\sqrt u}
 =\tanh\!\left(\frac{\log(v/u)}4\right).
\end{equation}
Equality holds precisely at $x=\sqrt{uv}$.
\end{lemma}
\begin{proof}
The maximum distance to the chord occurs at the kink. Substitution
gives the displayed fraction. Its numerator after division by $x$ is
$u+v-x-uv/x$, largest when $x+uv/x=2\sqrt{uv}$.
\end{proof}

\begin{proof}[Proof of Theorem~\ref{th:exact}]
The left side of~\eqref{eq:root} increases continuously from zero to
infinity, proving existence and uniqueness. For a fluid curve of
positive error put $d'=n e_k(f_{\F})$. Take the $k$ intervals of
Lemma~\ref{lem:interval} and count, with multiplicity, the kinks of
the $n$ terms of~\eqref{eq:rep} strictly inside each interval.
Write $l_i$ for these counts. They sum to at most $n$.
By linearity of chord interpolation and~\eqref{eq:gap},
\[
 d'\le l_i\tanh\!\left(\frac{\log(t_i/t_{i-1})}4\right)<l_i .
\]
In particular positive loss requires $n\ge k$. It also gives
\begin{equation}\label{eq:logs}
 \log R\ge4\sum_{i=1}^k\artanh(d'/l_i)
       \ge4\sum_{i=1}^k\artanh(d'/m_i).
\end{equation}
Indeed $x\mapsto\artanh(d'/x)$ for $x>d'$ has derivative
$-d'/(x^2-d'^2)$ and positive second derivative. Increasing the
total count to $n$ can only decrease the sum, and transferring a unit
from a larger to a smaller count decreases it when the difference is at
least two. Thus the balanced counts minimize the sum. In particular
$d'<\min m_i$ since $d'<\min l_i\le\floor{n/k}$. The upper bound follows.

For any nondecreasing function taking values in
$\{0,1/n,\ldots,1\}$, group the integers $0,\ldots,n$ consecutively
into groups of at most $\floor{n/k}+1$ values, beginning at zero.
At most $k$ groups are needed since $k(\floor{n/k}+1)\ge n+1$.
The preimage of a nonempty group is an interval and rounding down to
its least allowed value divided by $n$ loses at most $\floor{n/k}/n$.
This proves the second upper bound for all $k$, including $k>n$.

To attain both bounds set $t_0=a$ and use
\begin{equation}\label{eq:witness}
 t_i=t_{i-1}\left(\frac{m_i+d}{m_i-d}\right)^2,\qquad
 x_i=\sqrt{t_{i-1}t_i},\qquad
 \text{$m_i$ jobs have slack }1/x_i .
\end{equation}
Equation~\eqref{eq:root} gives $t_k=b_1$, so every slack is strictly
inside the duration window. Take $r=n$ and $B=nH_0$.
On each interval the only nonlinear terms in the fluid curve are
the $m_i$ coincident caps at $x_i$. The gap is exactly $d/n$ by
Lemma~\ref{lem:hinge}. Lemma~\ref{lem:interval} proves optimality.
The nonpreemptive curve has $k$ interior jumps of sizes $m_i/n$.
At least one falls strictly inside a piece. At a jump of height $J$
any safe function continuous there loses at least $J$, by taking
the limit from the low side. This proves the matching lower bound.
Equal counts yield~\eqref{eq:equal}.
\end{proof}

\begin{corollary}[All extremal fluid curves]\label{co:extreme}
For $1\le k\le n$ every maximizing fluid curve on $I$ has the form in
\eqref{eq:witness}, up to permutation of the balanced group sizes.
This classifies curves and their effective slacks, not all underlying
physical schedules.
\end{corollary}
\begin{proof}
Equality in~\eqref{eq:logs} requires that all $n$ kinks be counted
and that the counts be balanced. It requires equality on every
interval in the summed single-cap bound. Each individual bound must
therefore be tight, placing all its kinks at the geometric mean.
The forced interval ratios give~\eqref{eq:witness}.
\end{proof}

\begin{corollary}[Removing the population restriction]\label{co:general}
For all finite nondecreasing concave functions on $[0,\infty)$ with
values in $[0,1]$ the exact worst loss on $I$ is
\begin{equation}\label{eq:free}
 U_k(R)=\frac1k\tanh\!\left(\frac{\log R}{4k}\right).
\end{equation}
On the unbounded window $q\in[a,\infty)$ the supremum of the fluid
loss at fixed $n,k$ is $\floor{n/k}/n$.
\end{corollary}
\begin{proof}
For an admissible function polygonal on $I$, each interior slope drop $\delta_x$
at $x$ contributes $x\delta_x\,\phi_x$ up to an affine term. The
sum of the weights is the difference of the last and first affine
intercepts. It is at most one, since the last slope is nonnegative
and the first affine line, extended to zero, majorizes $f(0)\ge0$
by concavity on the full half-line.
The proof of~\eqref{eq:logs} with real weights of total at most one
gives equal optimal weights $1/k$ by convexity. General functions
follow by fine chord interpolation on $I$, which converges uniformly
from below by continuity, and preserves the two endpoint restrictions
on slopes and intercepts. A $k$-group construction attains the bound.

On the unbounded window, restriction to finite windows and
$R\to\infty$ in~\eqref{eq:root} give the lower bound for $k\le n$.
For the upper bound, list all kinks strictly above $a$ in increasing
order with multiplicity. Set $h=\floor{n/k}$ and take the entries
with indices $(h+1),2(h+1),\ldots$ up to the length of the list.
There are at most $k-1$ such indices. Merge repeated selected
locations and include $a$ as the first knot. Between successive selected locations there
are at most $h$ unselected interior kinks, each contributing loss at
most $1/n$ to the chord. On the final ray use the value at its left
endpoint. At most $h$ terms can still increase. The same construction
is exact for $k>n$.
\end{proof}

\subsection{A sharp local guarantee and its scheduling realization}
\label{sec:bridge}

The function class in Corollary~\ref{co:general} also describes a
single calendar cell. The left endpoint of its argument is important.

\begin{theorem}[Local loss and realization]\label{th:bridge}
In Theorem~\ref{th:clock}, normalize by a fixed power bound so that
$0\le V\le1$. Write $x=1/s-1/\Delta$. Every continuous
nondecreasing concave polygonal function $F:[0,\infty)\to[0,1]$ with
finitely many pieces occurs as $V(s)=F(x)$ in the single-pool model
of Section~\ref{sec:network}. On any $0<s_-<s_+<\Delta$ the exact
worst loss with $k$ pieces affine in $1/s$ is
\begin{equation}\label{eq:shift}
 U_k\!\left(\frac{1/s_--1/\Delta}{1/s_+-1/\Delta}\right).
\end{equation}
If $s_+=\Delta$ or the window extends to $s\downarrow0$, the supremum
is $1/k$. This class allows the ordinary power cap to vary across
instances. The value at $T=\tau$ is excluded.
\end{theorem}

\begin{proof}
Let $c_0=F(0)$ and let $x_i>0$ denote the kinks. The final slope is
zero by boundedness. If $a_i$ is $x_i$ times the slope drop at $x_i$,
then $F(x)=c_0+\sum_i a_i\min(1,x/x_i)$ and
$c_0+\sum_i a_i\le1$.

Use a baseline of one up to $\tau+\Delta$ and zero afterwards, with
horizon $2(\tau+\Delta)$. For each kink put $h_i=a_i/x_i$ and give
one job work $a_i\Delta$, window $[\tau,\tau+\Delta)$ and rate limit
$a_i+h_i/\Delta$. In the same window a fixed job consumes
$1-c_0-\sum_i a_i$ throughout. One movable job with rate limit one
over the full horizon needs work $\tau+c_0\Delta$. The baseline
uses this job first at rate one and then at rate $c_0$ in the cell.
Take ordinary capacity $1+\sum_i h_i/\Delta$ in the cell and one
elsewhere. Omit jobs with zero work.

The movable job can go entirely after the cell. For each kink job the
least possible mean rate on the first $s$ units of the cell is
\[
 \frac{[a_i\Delta-(\Delta-s)(a_i+h_i/\Delta)]_+}{s}
 = [a_i-h_i x]_+ .
\]
Using these constant rates and completing the remaining work at
constant rates during the ordinary phase is feasible. The minimum
aggregate mean thus also gives the minimum peak during service.
Subtracting it from one gives $F(x)$, including the case $s=\Delta$
when the ordinary phase is absent.

By Theorem~\ref{th:clock} the normalized curve is nondecreasing and
concave on the translated half-line. Translation preserves affine
pieces. Corollary~\ref{co:general} proves the upper bound, and the
realization above supplies its extremizers. At either limiting
endpoint, interior subwindows have arbitrarily large ratios in
\eqref{eq:shift}. Their sharp losses tend to $1/k$. Rounding a
monotone curve down to $0,1/k,\ldots,(k-1)/k$ gives the reverse bound.
\end{proof}

The ordinary power limit is important when a service can end at the
far end of a cell. We next hold that limit fixed. Use dimensionless
coordinates here, so $y=\Delta/s-1$.

\begin{theorem}[A fixed ordinary power cap]\label{th:cap}
In the finite single-pool model let the baseline and the ordinary
cap in the current cell be $1$ and $\kappa\ge1$. Fix
$0<s_-<s_+\le\Delta$ and put $L=\Delta/s_+-1$, $U=\Delta/s_--1$.
The exact worst loss over these networks with $k$ pieces affine in
$1/s$ is
\begin{equation}\label{eq:cap}
 \min_{0\le t\le1}
  [1+t(\kappa-1)]\, U_k\!\left(\frac{U+t}{L+t}\right),
 \qquad U_k(\infty)=1/k .
\end{equation}
The maximum over networks is attained. In particular the loss is at
most $\kappa U_k(s_+/s_-)$, with equality for $\kappa=1$.
For every fixed finite $\kappa$ the worst loss has order $k^{-2}$
even if $s_+=\Delta$.
\end{theorem}

\begin{proof}
Write $F(y)=V(\Delta/(1+y))$. Each retained bound
in~\eqref{eq:branch} extends to a nondecreasing concave function on
$y\ge-1$, since $z=(1+y)/\Delta\ge0$. At $y=-1$ the constant
bounds are nonnegative by feasibility, and the others have value
$a_0\ge1-\kappa$. Their minimum extends $F$, is bounded above by
one by the empty cut and satisfies $F(0)\ge0$. By concavity
$F(-t)\ge-t(\kappa-1)$. Put $M=1+t(\kappa-1)$. Then
\[
 w\longmapsto [F(w-t)+M-1]/M,\qquad w\ge0,
\]
has values in $[0,1]$. Corollary~\ref{co:general} on $[L+t,U+t]$
gives the indicated bound after undoing the transformation. We may
use chords, which after undoing the shift are nonnegative on
$[L,U]$ because their endpoint values are. For $L+t=0$ use
monotone rounding instead.

Let $t$ minimize~\eqref{eq:cap}. We may assume $L+t>0$.
Indeed if $L=0$ the factor $kU_k((U+t)/t)$ equals
$(1-h)/(1+h)$ for $h=(t/(U+t))^{1/(2k)}$, so a sufficiently small
positive $t$ improves on zero. Set
\[
 r=\left(\frac{U+t}{L+t}\right)^{1/(2k)},\qquad
 z_i=(L+t)r^{2i-1},\qquad
 H_*=\frac1k\sum_{i=1}^k\frac1{z_i}.
\]
The logarithmic derivative of the objective in~\eqref{eq:cap} is
\[
 \frac{\kappa-1}{M}
 -\frac{1/(L+t)-1/(U+t)}{k(r-1/r)}
 =\frac{\kappa-1}{M}-H_* ,
\]
by summing a geometric progression. It vanishes at an interior
minimum, is nonnegative at a minimizing left endpoint and nonpositive
at a minimizing right endpoint.

Choose kink locations $y_i=z_i-t$ and weights
$p_i=M y_i/(kz_i)$. The derivative conditions give
\begin{equation}\label{eq:sumcaps}
 \sum_i p_i=M(1-tH_*)\le1,\qquad
 \sum_i p_i(1+1/y_i)=M(1+(1-t)H_*)\le\kappa .
\end{equation}
In the interior both are equalities. At $t=0$ the first is automatic,
and at $t=1$ the second is automatic. Set $c_0=1-\sum p_i$ and
realize $F(y)=c_0+\sum_i p_i\min(1,y/y_i)$ as in
Theorem~\ref{th:bridge}. Each kink job needs $p_i\Delta$ work with
rate limit $p_i(1+1/y_i)$. There is no fixed job. Under the baseline
the movable job fills the unused fraction $c_0$. Under service it
moves entirely past the cell, so~\eqref{eq:sumcaps} suffices for the
ordinary phase, even at the prescribed cap.

On $[L,U]$, adding $M-1$ and changing to $w=y+t$ gives exactly
$\sum_i (M/k)\min(1,w/z_i)$, since each term has slope
$M/(kz_i)$ before saturation and the final value is $M$.
The $k$ geometric intervals with endpoints $(L+t)r^{2i}$ therefore
certify the claimed loss by Lemmas~\ref{lem:interval}
and~\ref{lem:hinge}. Finally the objective is at least
$U_k(s_+/s_-)$ for all $t$ and equals $\kappa U_k(s_+/s_-)$ at
$t=1$. These bounds give the order and the case $\kappa=1$.
\end{proof}

For example, take a unit cell, $1/2\le s\le1$, $\kappa=4$ and $k=1$.
At $t=1/3$ the bound in~\eqref{eq:cap} is $2/3$, improving on
$4U_1(2)\simeq0.68629$. One job needs one unit of work by the end
of the cell and has rate cap four. It gives $F(y)=\min(1,3y)$ on
$[0,1]$. The chord $y$ loses exactly $2/3$ at $s=3/4$.
This also certifies the minimum over $t$ directly.

\subsection{Comparison with relative approximation}\label{sec:relative}
For bounded $V$ set $x=\Delta-s$ and $F(x)=sV(s)/\Delta$, with
$F(\Delta)=0$. Apply the bounded-interval transformation of
\cite[Section~5]{denktas} on $[0,\Delta]$. It gives
$y=x/(\Delta-x)=\Delta/s-1$ and $(1+y)F(x)=V(s)$, hence exactly
the local coordinate up to affine scaling and the ratio in
Theorem~\ref{th:bridge}. That transformation assumes concavity of $F$.
Theorem~\ref{th:clock} derives it by constructing feasible schedules.

For $a=\arcosh(\sqrt R)/k$ the sharp relative factor for $f\le g\le Df$
is $D=\cosh^2(a/2)$ \cite[Theorem~1]{denktas}. If $0\le f\le1$,
scaling to $g/D$ gives the absolute bound $1-1/D=\tanh A(a)$ where
$A(t)=\tfrac12\log\cosh t$. This equals $U_k(R)$ for $k=1$.
For $k>1$ and $R>1$, strict concavity gives $\tanh(kt)<k\tanh t$
for $t>0$. Integrating gives $A(ka)<k^2A(a)$, so
\[
 U_k(R)=\tfrac1k\tanh(A(ka)/k)
 <\tfrac1k\tanh(kA(a))<\tanh A(a)=1-1/D .
\]
At $R=k=2$ the respective bounds are $0.04321362$ and $0.04702190$.
The uniform rescaling also discards the integral intercept counts
of the finite population.

\section{Integer offers, preemption and population size}\label{sec:pre}

\begin{theorem}[Preemption and the order of limits]\label{th:pre}
Write $J_n=n-\floor{n/R}=\ceil{n(1-1/R)}$.
If $k>J_n$, then $E_{\PR}(n,k,R)=0$. If $1\le k\le J_n$, then
\begin{equation}\label{eq:prebounds}
 \max\{1/n,E_{\F}-1/n\}\ \le\ E_{\PR}\ \le\
 \min\{\floor{J_n/k}/n,\ E_{\F}+C/n\},
\end{equation}
where $C=1$ if $R\le2$ or $k\ge\ceil R$, and $C=\ceil R-1$ otherwise.
For $k\ge\ceil R$, put $c_R=1-1/R$ and
$n_0=\floor{(k-1)/c_R}+1$. Then
\begin{align}
 \sup_{n\ge1} E_{\F}(n,k,R)&=U_k(R)\sim\frac{\log R}{4k^2},
 \label{eq:freef}\\
 \sup_{n\ge1} E_{\PR}(n,k,R)&=\frac1{n_0}\sim\frac{1-1/R}{k}, \label{eq:freep}\\
 \sup_{n\ge1} E_{\NP}(n,k,R)&=1/k. \label{eq:freen}
\end{align}
Here the asymptotics are for fixed $R$ as $k\to\infty$. Under the
joint scaling $k^2/n(k)\to0$, the populations in
\eqref{eq:witness} simultaneously have losses asymptotic to
$\log R/(4k^2)$ for both divisible and integer preemptive execution,
and $1/k$ for nonpreemptive execution.
\end{theorem}

\begin{proof}
The preemptive curve is $\floor{n f_{\F}}/n$.
Set $v=\floor{n f_{\F}(b_1)}$. Concavity from the origin gives
$n f_{\F}(a)\ge v/R$, so the number of upward unit steps is at most
$v-\floor{v/R}\le J_n$. The inequality holds because the integer
function $v-\floor{v/R}$ is nondecreasing. The staircase is exact
with $J_n+1$ pieces. To realize all $J_n$ jumps in the interior, take
unrestricted recovery and $n$ identical slacks just larger than $T_-$,
small enough to leave $\floor{n s_i/T_+}=\floor{n/R}$.
The last threshold is reached before $q=b_1$.
For $k\le J_n$ at least one jump of height $1/n$ is missed.

Any safe minorant of $f_{\PR}$ is safe for $f_{\F}$, with at most
$1/n$ more loss. This proves the rest of the lower bound.
Group the consecutive integer levels from the lowest to the highest
into blocks of size at most $\floor{J_n/k}+1$. Rounding down within
each block uses at most $k$ pieces and proves the first upper bound. If $f_{\F}(a)\ge1/n$, subtract $1/n$ from the
optimal fluid chord interpolant. Its values stay nonnegative,
and the result lies below the preemptive curve with loss at most
$e_k(f_{\F})+1/n$. If $f_{\F}(a)<1/n$, then $n f_{\F}(b_1)<R$.
The zero offer loses at most $(\ceil R-1)/n$, and there are at most
$\ceil R$ different integer levels, giving zero loss for $k\ge\ceil R$.
This proves~\eqref{eq:prebounds} without clipping a line inside a
piece.

Equations~\eqref{eq:freef} and~\eqref{eq:freen} follow from
Theorem~\ref{th:exact} and Corollary~\ref{co:general}.
For~\eqref{eq:freep}, $n_0$ is the least population with
$J_n\ge k$, and $J_{n_0}=k$. Whenever $k\le J_n<2k$, the two bounds
in~\eqref{eq:prebounds} already agree at $1/n$. If $J_n\ge2k$,
then $n>(2k-1)/c_R$. Using $k\ge\ceil R\ge2$ and
$\log R\le R-1=c_R R$ gives
\begin{equation}\label{eq:squeeze}
 E_{\PR}\le \frac1n+U_k(R)
 <\frac{c_R}{2k-1}+\frac{c_R}{4k}
 <\frac{c_R}{k}\le\frac1{n_0}.
\end{equation}
The population $n_0$ therefore attains the maximum.

Finally $d$ in~\eqref{eq:root} satisfies
\[
 \floor{n/k}\tanh\!\left(\frac{\log R}{4k}\right)
 \le d\le \frac nk\tanh\!\left(\frac{\log R}{4k}\right).
\]
The lower bound uses $m_i\ge\floor{n/k}$ and the upper bound follows
from~\eqref{eq:free}. Thus the two exact losses in~\eqref{eq:exact}
have the asserted asymptotics when $k^2/n\to0$. For the same jobs
the individual preemptive error is within $1/n$ of the fluid error
for large $k$, by the preceding comparison (indeed all slacks are
in the window, giving $f_{\F}(a)\ge 1/R$). This proves the simultaneous
statement.
\end{proof}

For fixed $R$, the full range of orders on the positive part of the
preemptive worst loss follows from the same bounds. For $k\le J_n$,
\[
 E_{\PR}(n,k,R)\asymp_R k^{-2}+1/n .
\]
Indeed $E_{\PR}\ge\max(1/n,E_{\F}/2)$ and
$E_{\F}\ge U_k(R)/2$ by the lower estimate for $d$.
The reverse bound follows from~\eqref{eq:prebounds}.
For example $n=\ceil{k^{3/2}}$ gives order $k^{-3/2}$ for the
preemptive worst loss.

\begin{remark}[An integer quotation rule changes the comparison]
The integrality assumption in Theorem~\ref{th:pre} concerns execution.
If the operator also demands integer-valued offers in units of one
job, every affine piece is constant. For the preemptive staircase
all levels from its minimum to maximum occur, since the fluid curve
is continuous. With $J$ unit jumps, one piece of loss at most $h/n$
can cover at most $h+1$ consecutive levels for integer $h\ge0$.
Grouping consecutive levels attains the bound. Thus the exact worst
loss with integer quotations is $\floor{J_n/k}/n$.
Even with $k^2/n\to0$ this is asymptotic to $(1-1/R)/k$.
\end{remark}

\begin{example}[A common population]\label{ex:common}
Take $T_-=1/2,\ T_+=H_0=1,\ n=4096,\ k=8,\ r=n,\ B=n$.
Use 512 jobs of slack $2^{-(2i-1)/16}$ for each $i=1,\ldots,8$.
The fluid chord knots are $2^{i/8}$, $0\le i\le8$.
The optimal fluid and nonpreemptive losses are $0.27072\%$ and
$12.5\%$ of baseline power, respectively. For these same jobs,
Appendix~\ref{sec:certificate} gives the exact preemptive optimum
\[
 e_8(f_{\PR})=
 \frac{24}{4096}\,\frac{2-2^{15/16}}{2-(489/512)2^{15/16}}
 \simeq 0.29084005\%.
\]
This preemptive value is for one population. The outer maximum
in~\eqref{eq:outer} may be higher.
These are constructed boundary-approximation losses. They do not
measure the difference between two physical service capabilities.
\end{example}

\subsection{Separation with active recovery constraints}

The simultaneous maximizers above have unrestricted recovery. A
separation of orders also occurs when the recovery limits matter.

\begin{proposition}[A constrained population]\label{pr:active}
Take $H_0=T_+=4,\ T_-=1,\ n=5m,\ r=3m,\ B=17m/2$, with $k$ dividing
$m$. There are common slacks for which
\[
 e_k(f_{\F})\ge\tfrac15 U_k(7/6),\qquad
 e_k(f_{\NP})\ge 1/(5k).
\]
Removing either recovery limit strictly increases the divisible
capability at some duration. If $k^2/m\to0$, the divisible and integer
preemptive errors for these jobs have order $k^{-2}$, and the
uninterrupted error has order $k^{-1}$.
\end{proposition}
\begin{proof}
Give $2m$ jobs slack $5/4$ and $m$ jobs the slacks from~\eqref{eq:witness}
for the duration subwindow $[3/2,7/4]$. Of the remaining jobs,
$m$ have slack $13/4$ and $m$ have slack $4$. Denote the mean of the middle list by $\bar s$.
The successive differences $S_j-S_{j-1}$ are already nondecreasing.
They are the first $3m$ slacks followed by $m$ copies of 2 and $m$
copies of $11/4$. Indeed for $j>3m$ the difference is
$s_{(j)}-s_{(j-3m)}$.
Consequently, before applying $B$, the recovered volume is
$\sum_j\min(T,S_j-S_{j-1})$, by minimizing the partial sums in
\eqref{eq:fluid} after multiplication by $T$.

On the subwindow the volume is at most
$m(5/2+7/4+2\cdot7/4)<B$. Only the middle list has internal kinks.
Adding affine terms leaves all chord gaps unchanged, so restriction
to this subwindow gives the first lower bound. Only the $2m$ long
jobs and the middle list are eligible there. Neither cap reduces
their eligible count. The $k$ jumps have height $1/(5k)$ each.
The bounds of Theorems~\ref{th:exact} and~\ref{th:pre} give the
orders claimed, using $f_{\F}(1/4)=17/40$ for the individual
preemptive comparison.

At $T=17/8$, the volume divided by $m$ is $53/8+\bar s$.
Removing the capacity limit increases this by $1/8$ while keeping
the result below $17/2$. At $T=4$ removing the energy budget raises
the same normalized volume from $17/2$ to $29/4+\bar s$.
\end{proof}

\subsection{Monotone offers and the uninterrupted curve}

The fluid chords and the nonpreemptive level groups are already
nondecreasing in $q$. In the preemptive case, preserving the shape
of the offer also costs nothing for the following range of budgets.

\begin{proposition}[Shape of a best preemptive offer]\label{pr:shape}
Let $k\ge\ceil R$ and fix one population. If $e_k(f_{\PR})>0$, the
optimal loss is attained by a continuous nondecreasing concave offer
with at most $k$ affine pieces. If $e_k(f_{\PR})=0$, the staircase itself
uses at most $k$ pieces.
\end{proposition}
\begin{proof}
Use job units. Write $F=n f_{\F}$, $g=\floor{F}$, $v=g(b_1)$,
$J=v-g(a)$. The continuous nondecreasing $F$ gives precisely $J$
jumps in $(a,b_1]$, including a possible terminal jump. With $k>J$
the assertion follows directly. Otherwise at least one jump costs
one unit, even if a terminal jump is represented by a singleton.
Level grouping gives an attainable tolerance
\[
 d_0=\floor{J/k}\le\floor{v/R}\le g(a).
\]
Let $1\le d\le d_0$ be feasible. Join the actual values of $g$
at $a$, the jumps and $b_1$, using a repeated endpoint just once.
The resulting polygon $\Gamma$ is concave. Interior vertices lie
on $F$ and the endpoint values may only have been lowered.
Also $g\le\Gamma\le F$, hence $\Gamma-d\le g$.

On any one interval $D$ of a feasible offer let $\ell$ be its affine
piece. Every chord between two graph points of $g$ in $D$ lies
above $\Gamma-d$ between those points. This holds at the endpoints.
At each intervening jump it holds because the chord dominates
$\ell\ge g-d=\Gamma-d$. Between these tests both functions are affine.

Consequently the convex hull of the epigraph of $g$ restricted to
$D$ lies above $\Gamma-d$. Indeed at a fixed abscissa the lowest
combination of any finite list uses at most two points, by the two
linear constraints on the weights. Separate this hull from the open
hypograph of $\Gamma-d$ over $(a,b_1)$. The separating line $L_D$
satisfies $L_D\ge\Gamma-d$ on $I$ and $L_D\le g$ on $D$. A vertical
separator is impossible for a nondegenerate $D$ because the horizontal
projections overlap in their interiors. For a singleton take a support
of $\Gamma-d$ there.

A negative slope can be replaced by the constant $L_D(b_1)$.
A slope exceeding $\Gamma'_+(a)$ can be reduced to that value while
fixing $L_D(a)$. Both changes preserve the inequalities.
The minimum of these lines is nonnegative since $g(a)\ge d$.
It is safe on $I$, costs at most $d$ and has the claimed shape.
Taking tolerances down to the infimum preserves this description by
compactness, since initial values lie in $[0,n]$, slopes are bounded
and a line may be repeated to fill the budget.
\end{proof}

The budget condition matters. Take $R=4$, $I=[1,4]$, $n=3$, $k=2$
and three slacks $1/4$ with unrestricted recovery. The staircase
$\floor{3q/4}$ has optimal loss one in job units by grouping.
A nonnegative concave minorant vanishes on the initial plateau and
therefore on the entire interval, losing three units at the end.

A different comparison arises when the uninterrupted curve is easier
to describe.

\begin{example}[Equally spaced thresholds]\label{ex:grid}
Take $r=n$, $B=nH_0$ and slacks $1/x_i$, with
$x_i=a+i\delta$ and $\delta=(b_1-a)/n$, $1\le i\le n$.
For $2\le k\le n$ and $m=\floor{n/(2k)}$ we have
\[
 e_k(f_{\NP})=1/n,\qquad
 e_k(f_{\F})\ge (1-1/R)m^2/(2n^2).
\]
Indeed $f_{\NP}(q)=\floor{(q-a)/\delta}/n$. The two-piece offer
$[(q-a)/\delta-1]_+/n$ is safe with loss $1/n$. At least one of
the $n$ jumps, including the possible boundary at $b_1$, cannot
be separated from its left limit with $k$ pieces.

For $m>0$ take $k$ successive intervals of $2m$ grid steps starting
at $a$. On $[u,v]$ from this list, a cap at $x_i\in(u,v)$ contributes
$\min(x_i-u,v-x_i)/(2n x_i)$ to the fluid chord gap at the midpoint.
The numerators sum to $\delta m^2$. Replacing $x_i$ in each denominator
by $b_1$ and applying Lemma~\ref{lem:interval} proves the bound.
At $n=4096,R=2,k=8$ the uninterrupted loss is $1/4096$ and the
divisible loss is at least $1/1024$. Thus even integer preemption loses
at least $3/4096$, by~\eqref{eq:pre}. Along $k^2/n\to0$ the uninterrupted
loss is of smaller order than both others. The worst-case ordering
in Theorem~\ref{th:exact} does not hold for each population.
\end{example}

Conversely, the two suprema in Theorem~\ref{th:exact} are unchanged
if all slacks must be distinct. For $k\le n$, perturb each cluster
of~\eqref{eq:witness} to distinct thresholds within $\eta$ of $x_i$.
Fluid curves converge uniformly, hence so do the optimal losses by
the chord characterization. Choose disjoint fixed intervals of radius
$\rho$ about the original thresholds inside $I$. On at least one open
interval an offer is affine, with absolute slope at most $1/(2\rho)$
since its values lie in $[0,1]$. Comparing the two points $x_i\pm2\eta$
for $2\eta<\rho$ forces a loss at least $m_i/n-2\eta/\rho$ on the
uninterrupted curve. Let $\eta\downarrow0$. Thus the concentration of
thresholds matters even in the absence of exact ties.

\section{What a changing calendar can do}\label{sec:many}

For any bounded nondecreasing $f:I\to[0,1]$ the rounding in the
proof of Theorem~\ref{th:bridge} gives a $k$-piece safe staircase
of loss at most $1/k$. Each nonempty level set is an interval with
its actual boundary membership. A jump of height $J$ costs at least $J$ for a continuous
safe offer and at least $J/2$ for a continuous two-sided fit.
The next result shows why continuity alone does not yield a uniform
improvement when arbitrarily many calendar events are allowed.

\begin{theorem}[Positive slack does not give a uniform second order]\label{th:many}
Fix $0<T_-<T_+=b_0$. In the divisible single-pool model of
Section~\ref{sec:network} let the horizon be $2b_0$, with constant pool
capacity and a baseline at capacity until $b_0$ and zero afterwards.
Normalize by that capacity. Even restricting to instances with
$D_J>0$ for every nonempty $J$, the supremum of~\eqref{eq:metric} is
$1/k$ when the number of arrivals is unrestricted. The curves in the
construction are continuous. Allowing zero-slack jobs gives an
attained maximum $1/k$.
\end{theorem}
\begin{proof}
Use $k$ units, or rescale all rates and work by $1/k$ to keep the
capacity at one. Choose $k$ distinct times
$T_-<t_1<\cdots<t_k<b_0$. For each $i$ a rate-one job is released
at $t_i$, is due at $b_0$ and needs $b_0-t_i-\eta$ work.
A second rate-one job is available from zero, is due at $2b_0$ and
needs $t_i+\eta$ work. Choose $0<\eta<b_0-t_k$.
One baseline runs each second job up to $t_i+\eta$ and then its
partner to $b_0$. Under the ordinary cap all first jobs can run from
their releases until $b_0$ and all second jobs on $[b_0,2b_0)$.
This would give every job strictly more than its required volume,
so every nonempty cut has positive slack. Continuity follows from
Theorem~\ref{th:clock} on interiors, continuity from shorter durations
by~\eqref{eq:cut} (pass to the limit in each closed inequality),
and Corollary~\ref{co:zero} at boundaries, since
the empty-set cap is constant throughout the window.

At $T=t_i$ move all second jobs past $b_0$ and execute first jobs
within their windows. At most $i-1$ units need to run before $t_i$,
so the normalized offer is at least $(k-i+1)/k$.
At $T=t_i+\delta<b_0$ each of the first $i$ released jobs must run
for at least $\delta-\eta$ in $[t_i,t_i+\delta)$.
For $0<\eta<\delta$ this gives
\begin{equation}\label{eq:front}
 f(1/t_i)\ge\frac{k-i+1}{k},\qquad
 f(1/(t_i+\delta))\le\frac{k-i}{k}+\frac{i\eta}{k\delta}.
\end{equation}
Choose disjoint open intervals of a fixed radius $\rho>0$ about the
$1/t_i$, contained in $I$. For small $\delta$ each contains its
paired point $1/(t_i+\delta)$. One interval contains no boundary of
any given $k$-piece offer. On it the offer is affine with slope of
absolute value at most $1/(2\rho)$, since it lies in $[0,1]$.
At its center the loss is at least
\[
 \frac1k-\frac{\eta}{\delta}
        -\frac{\delta}{2\rho T_-^2}.
\]
Take $\delta\downarrow0$ and $\eta=\delta^2/b_0$. This gives the
lower bound uniformly over offers for each instance. With $\eta=0$
the first jobs fill their windows, and moving every second job past
$b_0$ gives exactly $k$ jumps of height $1/k$.
\end{proof}

The distinction between a fixed and a varying calendar is quantitative.
For a fixed finite network, Proposition~\ref{pr:patch} and separate
cell budgets give a second-order bound in the specified local
coordinates, with instance-dependent constants. The construction above
allows arbitrarily small slack and a number of arrivals increasing
with the budget. Its lower bound uses pieces affine in the original
$q$ coordinate. The accounting of coordinates, boundary locations and
schedule data must be specified in any comparison of storage costs.

\section{Implications and scope}\label{sec:discussion}
Theorem~\ref{th:clock} constructs schedules for intermediate durations
from two endpoint schedules. A compressed power offer alone still
requires schedule reconstruction. Neither guarantee addresses unknown
termination, repeated activations, migration costs or thermal dynamics.

There is a direct way to use the threshold in Proposition~\ref{pr:margin}.
Suppose the operator is assured that there are no slacks in $(\ell,u)$
and that recovery is unrestricted. For the requested $t_*$ test each
candidate fraction $\theta=j/n$, $0\le j\le n$, against
\[
 [0,\ell(1-\theta)]\ \cap\
 \bigcap_{v\in\{\ell,u\}}\!
 [v(h(v)-\theta),\,v(h(v)+\eps-\theta)]\ne\varnothing .
\]
Indeed, $vF(v)=v\theta+c$ at both endpoints, where $c$ is the sum
of the short slacks divided by $n$. This gives the test. Conversely,
given a point $c$ in the intersection, use slack $u$ for the $j$
long jobs and $c/(1-\theta)$ for the others, omitting the latter
when $\theta=1$. Thus the test is exact for observations of those
two values alone. Other observations may narrow the list. The
true count survives, and any two survivors differ in fraction by at
most the bound in Section~\ref{sec:precision}, since the lower bound
in~\eqref{eq:mod} used only these two values. In particular the test
returns one count if $\eps<D(1/n)$. With more than one surviving
count the smallest gives a safe offer under the stated hypotheses.

Examples~\ref{ex:common} and~\ref{ex:grid} keep the population size,
power, window and recovery resources fixed. Clustered deadlines can
force a large loss, whereas evenly spaced reciprocal thresholds put
the staircase near a straight line. A field study should record deadline
concentration alongside job counts and execution rules.

All results are analytical. The examples specify their inputs and
require no proprietary data. No field performance is inferred.

\appendix
\section{A finite certificate for Example~\ref{ex:common}}\label{sec:certificate}

Work in job units, with $q\in[1,2]$. Write $s_i=2^{-(2i-1)/16}$
for the eight group slacks, and $g(q)=\floor{512\sum_i\min(1,qs_i)}$.
One has $g(1)=2953$, $g(2)=4096$. For $2954\le j\le4096$ the
first point with $g\ge j$ is
\[
 x_j=\max_{0\le h\le7}
 \frac{j-512h}{512\sum_{i=h+1}^8s_i}.
\]
Indeed the unfloored curve is the minimum of the eight affine lines
and 4096. The $x_j$ form a strictly increasing convex sequence.
At $j=4073,4096$ the maximum uses $h=7$. Put
\[
 d=\frac{24(2-x_{4096})}{2-x_{4073}},\qquad v_0=1 .
\]
For each column $i$ in the table define the line $h_i$ and its
right endpoint $v_i$ by
\begin{align*}
 M_i&=\frac{b_i-d-a_i+1}{x_{b_i}-x_{a_i}},
 &h_i(q)&=a_i-1+M_i(q-x_{a_i}),
 &v_i&=x_{a_i}+\frac{c_i-a_i+1}{M_i}.
\end{align*}
\begin{center}
\begin{tabular}{@{}crrrrrrrr@{}}
\toprule
$i$ &1&2&3&4&5&6&7&8\\
\midrule
$a_i$ &2954&3196&3415&3608&3773&3908&4009&4073\\
$b_i$ &3084&3317&3525&3705&3855&3972&4053&4096\\
$c_i$ &3195&3414&3607&3772&3907&4008&4072&4096\\
\bottomrule
\end{tabular}
\end{center}

Here $M_i>0$, $h_i(x_{b_i})=b_i-d$, $h_i(v_i)=c_i$ and $v_8=2$.
The strict comparisons needed below are
\begin{align*}
 v_{i-1}&<x_{a_i}\le x_{b_i}\le x_{c_i}<v_i,&
 h_i(1)&>2953-d,\qquad h_i(x_{c_i})<c_i-1,\\
 M_i(x_{b_i}-x_{b_i-1})&<1,&
 M_i(x_{b_i+1}-x_{b_i})&>1\quad (i<8).
\end{align*}
The first difference inequality holds also for $i=8$.
To check the arithmetic using rationals, enclose $2^{1/16}$ between
$1.0442737824274138$ and $1.0442737824274140$ by raising to
power 16. Evaluate the formulas in order using interval endpoints
and the maximum of the lower and upper endpoints separately.
The smallest $x_{a_i}-v_{i-1}$ exceeds $6\cdot10^{-6}$,
the smallest $v_i-x_{c_i}$ exceeds $0.00039$, and the margins in the
two difference tests exceed $0.07$ and $0.009$, respectively.
The other strict line tests have margins above $0.02$.

For the upper bound use $\min_i h_i$. In each column the sequence
$j-h_i(x_j)$ is concave in $j$. Its maximum is $d$ at $b_i$ by
the two difference tests. Together with the test at 1 and the positive
slopes, this gives $h_i\ge g-d>0$ on the whole window.
On $[v_{i-1},v_i]$, $h_i$ is safe. At the first jump its value is
$a_i-1$, and at the last it is below $c_i-1$. The same concavity
gives $j-h_i(x_j)\ge1$ at every intermediate jump. This controls
the limits from the left. Before the first jump the level is
$a_i-1$ and after the last it is $c_i=h_i(v_i)$.
Thus the minimum is safe everywhere and has at most eight pieces.

For the reverse inequality one open interval $(v_{i-1},v_i)$ contains
no boundary of a proposed eight-piece offer. On this interval the
affine restriction is at most $a_i-1$ at $x_{a_i}$ by the left limit,
and at most $c_i$ at $v_i$ by the limit from inside. At $x_{b_i}$ it
is at most $h_i(x_{b_i})=b_i-d$. This forces loss $d$ even if jumps
between pieces are allowed. Dividing by 4096 proves the example.

\section*{Use of generative AI}
An AI assistant (DeepSeek-V4.1-Flash) was used for review and language polishing of the
manuscript. The authors reviewed all AI-assisted material and take full
responsibility for the content of this paper. The proofs are self-contained
except for standard results identified in the text.

\begingroup
\normalsize\raggedright

\endgroup
\end{document}